\documentclass[11pt]{article}
\usepackage[left=1in,top=1in,right=1in,bottom=1in,letterpaper]{geometry}
\usepackage[colorlinks,linkcolor=red,filecolor=blue,citecolor=blue,urlcolor=blue]{hyperref}
\usepackage{mathtools}
\usepackage{xurl}
\usepackage{amsthm,amsmath,amssymb,amscd}
\usepackage{mathrsfs}
\usepackage{amsfonts}
\usepackage[utf8]{inputenc}
\usepackage{graphicx}
\usepackage{float}
\usepackage{bbding}
\everymath{\displaystyle}
\usepackage{parskip}
\usepackage{subcaption}
\usepackage{enumerate}
\usepackage{bm,bbm}
\usepackage[shortlabels]{enumitem}
\usepackage{algorithm,algorithmic}
\usepackage{dsfont}
\usepackage{booktabs}
\usepackage{array,siunitx}
\usepackage{xspace}
\usepackage{pifont}
\usepackage{xcolor}
\usepackage{colortbl}
\usepackage{aliascnt}
\usepackage{mathpazo}
\usepackage{microtype}
\usepackage{natbib}
\usepackage{cleveref}
\numberwithin{equation}{section}

\usepackage{amsmath,amsfonts,bm}

\def\1{\bm{1}}

\def\vmu{{\bm{\mu}}}
\def\vsigma{{\bm{\sigma}}}
\def\veta{{\bm{\eta}}}
\def\vtheta{{\bm{\theta}}}
\def\va{{\bm{a}}}
\def\vb{{\bm{b}}}

\def\vg{{\bm{g}}}

\def\vo{{\bm{o}}}

\def\vu{{\bm{u}}}

\def\vz{{\bm{z}}}

\def\vlambda{{\bm{\lambda}}}
\def\vpsi{{\bm{\psi}}}

\def\vxi{{\bm{\xi}}}

\def\vA{{\bm{A}}}

\def\vU{{\bm{U}}}

\def\mzero{{\bm{0}}}

\def\mB{{\bm{B}}}

\def\mD{{\bm{D}}}

\def\mG{{\bm{G}}}

\def\mI{{\bm{I}}}

\def\mK{{\bm{K}}}

\def\mP{{\bm{P}}}
\def\mQ{{\bm{Q}}}
\def\mR{{\bm{R}}}

\DeclareMathAlphabet{\mathsfit}{\encodingdefault}{\sfdefault}{m}{sl}
\SetMathAlphabet{\mathsfit}{bold}{\encodingdefault}{\sfdefault}{bx}{n}

\newtheorem{theorem}{Theorem}[section]
\newtheorem{remark}{Remark}

\newaliascnt{lemma}{theorem}

\aliascntresetthe{lemma}
\newaliascnt{corollary}{theorem}
\newtheorem{corollary}[corollary]{Corollary}
\aliascntresetthe{corollary}
\newaliascnt{prop}{theorem}

\aliascntresetthe{prop}
\theoremstyle{definition}

\crefname{equation}{eq.}{eqs.}
\Crefname{equation}{Equation}{Equations}
\crefname{assumption}{Assumption}{Assumptions}
\Crefname{assumption}{Assumption}{Assumptions}
\crefname{theorem}{Theorem}{Theorems}
\Crefname{theorem}{Theorem}{Theorems}
\crefname{lemma}{Lemma}{Lemmas}
\Crefname{lemma}{Lemma}{Lemmas}
\crefname{corollary}{Corollary}{Corollaries}
\Crefname{corollary}{Corollary}{Corollaries}
\crefname{prop}{Proposition}{Propositions}
\Crefname{prop}{Proposition}{Propositions}
\crefname{definition}{def.}{defs.}
\Crefname{definition}{Def.}{Defs.}
\crefname{algorithm}{alg.}{algs.}
\Crefname{algorithm}{Alg.}{Algs.}
\crefname{figure}{Figure}{Figures}
\Crefname{figure}{Figure}{Figures}
\crefname{table}{Table}{Tables}
\crefname{section}{Section}{Sections}
\Crefname{section}{Section}{Sections}

\title{Linearize the World: A Linear-Quadratic Control Framework for World Models}
\author{Ziheng Cheng\thanks{IEOR, University of California Berkeley, Berkeley, CA, 94720. Email: ziheng\_cheng@berkeley.edu}, Xin Guo\thanks{IEOR, University of California Berkeley, Berkeley, CA, 94720. Email: xinguo@berkeley.edu. This author is supported in part by US NSF grant DMS\#2602035.},  Fanghan Liu\thanks{IEOR, University of California Berkeley, Berkeley, CA, 94720. Email: fanghan\_liu@berkeley.edu}, Qinxin Yan\thanks{IEOR, University of California Berkeley, Berkeley, CA, 94720. Email: qinxinyan@berkeley.edu}}
\date{\today}

\begin{document}
\maketitle

\begin{abstract}
    World models  enable image-goal control by predicting the effects
of candidate actions. This paper  introduces a Linear-Quadratic World
Model (LQ-WM), which jointly learns a visual encoder and latent dynamics
from RGB observations and executed actions. In LQ-WM, the latent dynamics is affine in the
current physical action at each fixed history. In the  training process, it combines
multistep latent prediction, RGB reconstruction and prediction, and
Gaussian regularization of the latent representations. At inference, it solves a model-based control problem to find successful executed actions.  
As the theoretical guarantee for LQ-WM, a universal approximation theorem is established.
\end{abstract}

\section{Introduction}
\label{sec:introduction}
World Models learn internal representations of an environment from visual and sensory observations, to capture its spatial structure and predict its evolution \citep{ha2018worldmodels}.
These predictions allow an agent to anticipate the consequences of its actions and plan toward a desired goal \citep{hafner2019planet,schrittwieser2020muzero,hafner2025dreamer,hansen2024tdmpc2}.
More recently, the scope of world models has expanded across visual and physical domains, including interactive video and spatial world generators \citep{brooks2024sora,worldlabs2025marble,worldlabs2026atlas, bruce2024genie} as well as expressive generative policies for robotic manipulation \citep{chi2023diffusion,shen2025videovla,ye2026dreamzero}.

A prominent approach to world modeling is the joint-embedding predictive architecture (JEPA) \citep{lecun2022path}.
In this framework, an encoder maps visual observations into a latent state space, where a dynamic predictor forecasts missing content or future states without pixel-level reconstruction \citep{assran2023ijepa,bardes2024vjepa}, 
providing a compact representation for image-goal planning from visual experience \citep{assran2025vjepa2,zhou2025dinowm,sobal2025pldm}.
Building on this foundation, LeWorldModel (LeWM) jointly trains the visual encoder and transition dynamics directly from pixels \citep{maes2026lewm}, coupling next-embedding prediction with Sketched Isotropic Gaussian Regularization (SIGReg) \citep{balestriero2025lejepa} to prevent representational collapse. 
At inference time, LeWM applies Cross-Entropy Method (CEM) by sampling action sequences, scoring latent rollouts against an encoded goal image, and iteratively refining candidate trajectories. 
Subsequent works build directly upon this formulation by exploring alternative latent geometries; notably, \citep{kuang2026lpwm} extends this line of work by enforcing sparse latent representations via distribution matching.

However, LeWM-style control suffers from two key limitations.
First, CEM is a heuristic sampling method whose repeated evaluation of candidate rollouts incurs substantial inference latency \citep{pinneri2021icem}. With finite sampling and iteration budgets, CEM provides no optimality guarantee for a nonconvex planning objective.
Second, the latent dynamics are governed by a general neural network; such black-box flexibility often introduces unnecessary nonlinear complexity that impedes efficient trajectory optimization.
Some works attempt to mitigate these bottlenecks via parallel action-prefix
prediction \citep{gao2026fastlewm}, sparse feature spaces that admit simpler
transition functions \citep{kuang2026lpwm}, or hierarchical planning across
temporal scales \citep{zhang2026hierarchical}.
Nonetheless, these methods still rely on CEM and its repeated rollout evaluations, which can incur substantial inference latency.

To address these challenges, we introduce the \emph{\textbf{L}inear-\textbf{Q}uadratic \textbf{W}orld \textbf{M}odel} (LQ-WM).
Its dynamic predictor captures nonlinear dependence on visual history while
remaining affine in the action.
Crucially, this structural design allows us to formulate inference-time planning as a convex quadratic program (QP), which can be solved with global optimality guarantees efficiently.

Our main contributions are summarized as follows:
\begin{itemize}[leftmargin=*]
    \item 
    We propose a flexible world model framework with action-affine dynamics and quadratic planning cost (Section \ref{sec:latent-dynamics}), unifying high-capacity visual representations with computationally efficient latent trajectory optimization at inference time. 
    
    Concurrently, \citep{pariente2026bilinear} also investigates structured world models by combining bilinearly parameterized latent dynamics with Gauss--Newton planning. However, it additionally fits a state and action-dependent planning residual in the dynamics after freezing the encoder and the bilinear transition function, which introduces nonlinear dependence on the action in the dynamics. Hence  it is effectively  similar to the nonlinear dynamics in LeWM \citep{maes2026lewm}. In contrast, LQ-WM preserves linear dependence on the action.

    \item 
    Across diverse 2D and 3D robotic control tasks (Section~\ref{sec:numerical-experiments}), LQ-WM consistently outperforms LeWM and recent variants, achieving higher task success rates while reducing inference latency substantially, demonstrating the practical potential of learning world models using a linear quadratic framework.

    \item 
    Theoretically, we further establish finite-horizon trajectory and cost approximation guarantees (Section \ref{sec:theory}), showing that linear quadratic control problem in the latent space can universally approximate arbitrary nonlinear control problem.

     Our analysis is based on the \emph{Koopman theory}, which uses nonlinear state features to  approximate
linear dynamics. Koopman theory has been extensively studied in the control theory (\citep{koopman1931hamiltonian, korda2018koopmanmpc, li2020compositional, mondal2024koopman, cibulka2025dictionaryfree}), and recently adopted in  ~\citep{zhang2026lalqr} to use learned
representations  for fast linear--quadratic control. Our focus is instead 
image-goal control from observation--action data, with executable action
decoding, quadratic online planning, and analysis of approximation and
error propagation. 

\end{itemize}

\section{Related Work}
\label{sec:related-work}

\subsection{World models}
\label{subsec:world-models}

Joint-Embedding Predictive Architectures (JEPAs) optimize predictive representations directly in latent feature space. Originating with I-JEPA for masked spatial context prediction in images \citep{assran2023ijepa}, this paradigm was extended to spatio-temporal video prediction by V-JEPA \citep{bardes2024vjepa}. LeJEPA further develops this representation-learning framework by combining a predictive objective with Sketched Isotropic Gaussian Regularization (SIGReg) to regularize the learned embedding distribution \citep{balestriero2025lejepa}. These methods establish a foundation for learning compact predictive representations. 

\subsection{Planning and control in world models}
\label{subsec:world-action-models-control}


\paragraph{Goal-conditioned planning with world models.}

Visual goal-directed planning increasingly operates directly within non-reconstructive latent spaces. Early approaches leverage frozen representations: DINO-WM rolls out pretrained visual features for image-goal reaching \citep{zhou2025dinowm}, whereas PLDM investigates latent trajectory optimization from reward-free offline datasets \citep{sobal2025pldm}. Scaling this paradigm, V-JEPA~2 adapts large-scale video backbones via action-conditioned fine-tuning on robotic interactions to guide manipulation toward target scenes \citep{assran2025vjepa2}. Moving beyond frozen feature extractors, LeWM jointly trains the visual encoder and forward dynamics from raw pixels, utilizing the Cross-Entropy Method (CEM) to iteratively optimize goal-reaching action sequences \citep{maes2026lewm}. Together, these frameworks establish the viability of planning entirely within learned visual state spaces without pixel-level decoding.

\paragraph{Structured dynamics.}
Imposing structural priors on latent transitions can substantially simplify downstream trajectory optimization at inference time. 
\citet{kuang2026lpwm} introduces LpWM to enforce sparse representations to reduce the predictor capacity required for planning. 
Delta-JEPA regularizes latent geometry by decoding executed controls from state displacements, which encourages action-sensitive latent transitions \citep{zhang2026deltajepa}. 
Bilinear World Models learns an action-affine backbone through a bilinear parameterization, but additionally trains state- and action-dependent residual that cannot preserve action affinity \citep{pariente2026bilinear}.
In contrast, LQ-WM captures rich nonlinear dependencies through history-conditioned drift and input matrices while strictly preserving an affine parameterization with respect to the instantaneous control.

\paragraph{Fast inference in world models.}
Because sampling-based trajectory optimization imposes severe computational overhead, some recent works also explore more efficient designs to reduce inference cost.
To reduce rollout latency, \citet{gao2026fastlewm} predict future embeddings from action prefixes in parallel, avoiding sequential one-step rollout and accelerating candidate evaluation within CEM.
Other approaches mitigate horizon complexity through temporal abstraction: \citet{zhang2026hierarchical} leverage latent macro-actions and coarse subgoal predictions to prune search depth, while H-JEPA establishes multi-scale latent hierarchies where high-level forecasts guide fine-grained planning \citep{zhang2026hjepa}.



\section{Linear-Quadratic World Model}
\label{sec:latent-dynamics}

In our world model, a controller observes a path of a moving object, selects a sequence of actions following each observation. The primary purpose of our world model is to ensure that controller achieves accurate goal-reaching with low inference,  after a fixed planning horizon.
Specifically,  we   consider discrete-time goal reaching using pixel observations and
executed actions only, where the goal is a pre-recorded image.

 Our proposed  control framework for world models is  built on the intuition in~\citep{maes2026lewm}.
Our model starts by  choosing some latent state space with proper encoder and decoder. In the training process, we will jointly learn the encoder and decoder along with  controlled affine dynamics for the state.
At the inference stage, 
we will assume quadratic loss functionals so that executed actions can be obtained  by solving an optimal  control problem in the latent space.
We will show that the linear-quadratic control framework, coupled with 
appropriate latent spaces, can achieve accurate goal-reaching with low inference cost.

\subsection{Action-affine latent dynamics}

Let $\mathcal O\subseteq \mathbb R^d$ denote the space of (pixel) observations with dimension $d\in \mathbb N$. 
Let $T\in\mathbb N$ denote the history length and $H\in\mathbb N$ the
planning horizon. 
At a decision time $t=T,\ldots, T+H-1$, the controller observes $\vo_{t-T+1:t}:= \{ \vo_{t-T+1}, \cdots,\vo_t\}$, and the goal observation is denoted by $\vo_g$.

Let
$\mathcal U:=\{\vu\in\mathbb R^{d_u}:\underline{\vu}\le\vu\le\overline{\vu}\}$
denote the set of feasible actions of dimension $d_u\in \mathbb N$.
{{Given the observed history
$\vo_{t-T+1:t}$ and past executed actions $\vu_{t-T+1:t-1}:=\{\vu_{t-T+1}, \cdots, \vu_{t-1}\}$, the controller selects $H$ future
actions $\vu_t,\ldots,\vu_{t+H-1}\in\mathcal U$}} so that the observation at time $t+H$ is close to $\vo_g$.

We assume that an encoder $ E_\vtheta:\mathcal O\to\mathbb R^{d_l}$ with parameters $\theta$ maps an observation $\vo\in \mathcal O$ and goal $\vo_g\in \mathcal O$ to $\vz=E_\vtheta(\vo)$ and $\vz_g=E_\vtheta(\vo_g)$, respectively, with the latent space of dimension $d_l\in \mathbb N$.
We also assume that the dynamics of the latent variable  $\vz$  is  as 
\begin{equation}
\label{eq:rgb-action-affine-transition}
\begin{aligned}
\vz_{t+1}
=f_\vpsi(\vz_{t-T+1:t},\vu_{t-T+1:t})
:=\vz_t+\vb_\vpsi(\vz_{t-T+1:t})+\mB_\vpsi(\vz_{t-T+1:t})\vu_t,
\end{aligned}
\end{equation}
where $\vb_\vpsi$ and $\mB_\vpsi$ are unknown functions taking values in $\mathbb R^{d_l}$ and
$\mathbb R^{d_l\times d_u}$, respectively.
At time $t$, $\vz_t$ depends on the
history $\vz_{t-T+1:t}$ and also the past actions
$\vu_{t-T+1:t-1}$. The current action $\vu_t\in \mathcal U$ enters linearly for each fixed history.

We will also assume a state decoder
$D_\vxi:\mathbb R^{d_l}\to\mathcal O$ with parameter $\vxi$ that maps the latent variable $\vz$ back to the space of pixel observations.

\subsection{Training procedures}
For planning accuracy, the training process is to learn the encoder $E_{\vtheta}$, $f_\vpsi:=(\vb_\vpsi, \mB_\vpsi)$, 
and the  decoder
$D_\vxi$. 
To this end, define, for two
 pixel observations $\vo$ and $\tilde\vo$, the image discrepancy
 $
\ell_{\rm pix}(\cdot , \cdot) $ as
$$
\ell_{\rm pix}(\vo,\tilde\vo)
:=\frac{1}{d}\sum_{\ell=1}^{d}\omega_\ell[\vo-\tilde\vo]_\ell^2
 +\frac{1}{d_P}\|\mP(\vo-\tilde\vo)\|_2^2,
$$
where the weights $(\omega_\ell)_{ l=1,\cdots d}$  are normalizing factors  determined from training-set image
variance, $\mP$ is spatial average pooling.

Let $H_{\rm tr}\in\mathbb N$ denote the training rollout horizon.
A training sample is a sequence $$(\vo_1,\vu_1,\ldots,\vo_{T+H_{\rm tr}-1}, \vu_{T+H_{\rm tr}-1},\vo_{T+H_{\rm tr}})$$
which consists of observations $(\vo_1,\ldots,\vo_{T+H_{\rm tr}})$
and  actions $(\vu_1,\ldots,\vu_{T+H_{\rm tr}-1})$ from a given data set. Note that this sequence is not necessarily a successful action-observation sequence, i.e., $\vo_{T+H_{\rm tr}}$ may not equal to $\vo_g$.

The encoder $E_\vtheta$ provides a sequence of latent states $\vz_{1:T+H_{\rm tr}}:=(\vz_1,\ldots,\vz_{T+H_{\rm tr}})$ with $\vz_j=E_\vtheta(\vo_j)$. Meanwhile, with given {{$\vz_{1:T}$ and the  action $\vu_{1:T-1}$}} from the training sample, the predicted trajectory $\widehat{\vz}_{1:T+H_{\rm tr}}:=(\widehat\vz_1,\ldots,\widehat\vz_{T+H_{\rm tr}})$ in the latent space is initialized
by $\widehat{\vz}_{1:T}=\vz_{1:T}$ and extended recursively by
\begin{equation}
\label{eq:rgb-action-affine-rollout}
\widehat{\vz}_{k+1}
=f_\vpsi(\widehat{\vz}_{k-T+1:k},\vu_{k-T+1:k}),\qquad k=T,\ldots,T+H_{\rm tr}-1,
\end{equation}
where $f_\vpsi$ is defined in~\eqref{eq:rgb-action-affine-transition}.

The encoder $E_{\vtheta}$, $f_\vpsi:=(\vb_\vpsi, \mB_\vpsi)$,  
and the  decoder
$D_\vxi$ are learned through minimizing the   training loss function $ \mathcal L_{\rm world}$, which measures the difference between $\vz_{1:T+H_{\rm tr}}$ and $\widehat{\vz}_{1:T+H_{\rm tr}}$ and is defined as
\begin{equation}
\label{eq:rgb-action-affine-training}
\begin{aligned}
\mathcal L_{\rm world}(\vtheta,\vpsi,\vxi)
:=\mathbb E_{\mathcal D}\!\left[
\sum_{j=1}^{T+H_{\rm tr}}
\big[\|\widehat{\vz}_j-\vz_j\|_2^2
+\ell_{\rm pix}(D_\vxi(\vz_j),\vo_j)
+\ell_{\rm pix}(D_\vxi(\widehat{\vz}_j),\vo_j)\big]
 \right]
 +\lambda_{\rm sig}\mathcal L_{\rm SIGReg}.
\end{aligned}
\end{equation}
The first term measures the difference in the latent state space, while the second and the third terms measures the difference in the pixel observation space. At each observed time, {$\mathcal L_{\rm SIGReg}$} 
compares the empirical characteristic functions of random
one-dimensional projections across the minibatch with the standard
Gaussian characteristic function \citep{maes2026lewm}. Let $\lambda_{sig}>0$ denote the weight for SIGReg as a hyperparameter.


\subsection{Planning in latent space: quadratic programming formulation}
After training, fix the learned state encoder $E_\vtheta$ and $f_\vpsi$ for the dynamics of the latent variables.
For $\vz,\vz_g\in\mathbb R^{d_l}$, define the goal discrepancy $\rho$ by
\begin{equation}
\label{eq:rgb-affine-goal-distance}
\rho(\vz,\vz_g):=\|\vz-\vz_g\|_2^2.
\end{equation}
With planning horizon $H>1$, for every action sequence $\vU:=\vu_{t:t+H-1}\in\mathcal U^H$, the action penalty $
\mathcal E(\vU)$ 
and slew penalty $\mathcal S(\vU)$,
representing the mean squared action norm and the mean
squared difference between successive actions respectively, are defined by
\begin{equation}
\label{eq: action_penalty}
    \mathcal E(\vU):=\frac{1}{H}\sum_{j=0}^{H-1}\|\vu_{t+j}\|_2^2,\qquad
\mathcal S(\vU):=\frac{1}{H-1}\sum_{j=0}^{H-2}\|\vu_{t+j+1}-\vu_{t+j}\|_2^2.
\end{equation}
We set $\mathcal S(\vU)=0$ when $H=1$. With hyperparameters
$\vlambda=(\lambda_{\mathrm T},\lambda_{\mathrm E},\lambda_{\mathrm S})$, define inference objective 
\begin{equation}
\label{eq:rgb-affine-calibrated-objective}
\begin{aligned}
J_\vlambda(\vU;\vz_{t-T+1:t},\vu_{t-T+1:t-1},\vz_g)
&=\frac{1}{H}\sum_{j=1}^{H}\|\widehat{\vz}_{t+j}-\vz_g\|^2
+\lambda_{\mathrm T}\|\widehat{\vz}_{t+H}-\vz_g\|^2+\lambda_{\mathrm E}\mathcal E(\vU)
+\lambda_{\mathrm S}\mathcal S(\vU).
\end{aligned}
\end{equation}
The planning dynamics is initialized by
$\widehat{\vz}_{t-T+1:t}=\vz_{t-T+1:t}$ and extended by
\begin{equation}
\label{eq:action-affine-planning-rollout}
\widehat{\vz}_{k+1}
=f_\vpsi(\widehat{\vz}_{k-T+1:k},\vu_{k-T+1:k}),
\qquad k=t,\ldots,t+H-1.
\end{equation}
At inference, the planning problem is to minimize the following objective over all $\vU\in\mathcal U^H$,  
\begin{equation}
\label{eq:rgb-affine-mpc}
\begin{aligned}
&J_\vlambda(\vU):=
J_\vlambda(\vU;\vz_{t-T+1:t},\vu_{t-T+1:t-1},\vz_g)\\
&\text{subject to \eqref{eq:action-affine-planning-rollout}.}
\end{aligned}
\end{equation}
When $\vb_\vpsi$ and $\mB_\vpsi$ are continuous, then the rollout and the
objective are continuous functions of $\vU$. Hence a minimizer exists
on the compact set $\mathcal U^H$.

\subsection{Control solvers}
\label{subsec:control-solvers}
  We use two solvers for this model-based control problem~ (\ref{eq:rgb-affine-mpc}).

\paragraph{Cross-entropy method.}
The cross-entropy method (CEM) searches over the  action
sequence $\vU\in \mathcal U^H$ by repeated sampling and selection
\citep{pinneri2021icem}. In each round, we draw independent standard
Gaussian vectors in $\mathbb R^{d_u}$ at a fixed set of interpolation
knots. Let $\veta^{(i)}$ be the knot values for candidate $i$, and let
$\mathcal I_H$ denote linear interpolation onto the $H$ action
indices. Given a mean sequence $\vmu$ and a componentwise sampling
spread $\vsigma$, the candidate is
\begin{equation}
\label{eq:rgb-affine-cem-sampling}
\vU^{(i)} =
\Pi_{\mathcal U^H}\!\left(
  \vmu+\vsigma\odot\mathcal I_H(\veta^{(i)})
\right),
\end{equation}
where $\Pi_{\mathcal U^H}$ is componentwise projection onto the
action box and $\odot$ denotes componentwise multiplication.
Interpolation correlates the perturbations of neighboring actions.
The candidate set includes the projection of the zero sequence and,
when available, the previous plan shifted by one action with its last
action repeated. From the lowest-cost sequences, we compute a new
mean $\vmu$ and componentwise standard deviation $\vsigma$
on the action grid, clipping the latter to prescribed bounds. CEM
returns the best feasible sequence encountered within its search budget.

\paragraph{Sequential quadratic programming.}
Given { an admissible action sequence $\vU$}, a sequential quadratic programming (SQP)
step refines it using a local quadratic model
\citep{watter2015embed}. We identify $\vU$ with the stacked
vector of its $H$ actions.
We write $\vg=\nabla_{\vU}J_{\vlambda}(\vU)$, which will be computed by
automatic differentiation. We then solve a constrained quadratic programming problem
\begin{equation}
\label{eq:rgb-affine-sqp-subproblem}
\begin{aligned}
\min_{\Delta\vU\in\mathbb R^{Hd_u}}\quad
  &\vg^\top\Delta\vU
   +\frac{1}{2}\Delta\vU^\top\mG\Delta\vU \\
\text{subject to}\quad
  &\vU+\Delta\vU\in\mathcal U^H,
  \qquad \|\Delta\vU\|_\infty\le r,
\end{aligned}
\end{equation}
where $\mG$ denotes the positive-definite curvature approximation
\begin{equation}
\label{eq:rgb-affine-sqp-curvature}
\mG:=b(\mI+\gamma\mD^\top\mD),
\qquad
b:=\max\!\left\{\frac{\|\vg\|_1}{Hd_u s},\varepsilon\right\},
\end{equation}
where $\mD$ takes first differences along the action sequence and is
the zero operator when $H=1$. The trust radius $r>0$ limits the size
of the update, $s>0$ scales the diagonal curvature, $\varepsilon>0$
sets its floor, and $\gamma\ge0$ penalizes variation between
successive action increments. The action bounds and the trust
region together form a box in $\Delta\vU$.

\section{Experiments}
\label{sec:numerical-experiments}

We evaluate our LQ-WM of
Section~\ref{sec:latent-dynamics} on four visual goal-reaching benchmarks: Two-Room,
Reacher, Push-T, and OGBench Cube \citep{park2025ogbench}. The experiments test whether learned controlled dynamics
and quadratic planning can achieve accurate goal-reaching
with low inference cost. We first describe the
shared framework, then compare  success rate and inference latency across
the four tasks. 

\subsection{Controller implementations}
\label{subsec:experimental-conventions}

 In the experiment, the controller uses history length $T=2$, and a chosen planning horizon $H$. At each time $t=T, \cdots, T+H-1,$ 
 encodes the two most recent RGB frames $(\vo_{t-1}, \vo_t)$
and the goal image $\vo_g$, takes the state-dependent affine transition
\eqref{eq:rgb-action-affine-transition} under a sequences of
actions $\vU$ and evaluates the cost function $J$ in 
\eqref{eq:rgb-affine-calibrated-objective}. The cost function uses the mean
and terminal squared latent distances and the two quadratic
action penalties~\eqref{eq: action_penalty}. The controller executes the first action of the
selected sequence and replans from the new observation. Table~\ref{tab:affine-controller-settings} records the planning parameters for all four tasks. 

\begin{table}[tbp]
\centering
\small
\caption{Planning parameters for the action-affine controllers used in
the 150-start CEM and SQP comparisons. }
\label{tab:affine-controller-settings}
\begin{tabular}{@{}lcccc@{}}
\toprule
Parameter & Two-Room & Reacher & Push-T & OGBench Cube \\
\midrule
Latent dimension $d_l$ & 32 & 32 & 64 & 64 \\
Raw action dimension $d_u$ & 2 & 2 & 2 & 5 \\
Planning horizon $H$ & 15 & 25 & 18 & 25 \\
\addlinespace
CEM rounds & 8 & 8 & 8 & 8 \\
CEM candidates per round & 512 & 512 & 384 & 512 \\
CEM elites per round & 32 & 32 & 12 & 32 \\
\bottomrule
\end{tabular}

\end{table}

\subsection{Evaluation protocol}
\label{subsec:unified-evaluation}

Recall that the goal of each task is a pre-recorded RGB image, denoted as $\vo_g$.
Each episode allows at most 50 executed actions and uses the
environment's native success criterion. The evaluation harness uses
simulator state to restore recorded starts and score success. 

We report the result for 150 starts for the four tasks, and compare the success rates and latency with~\citep{gao2026fastlewm} and~\citep{maes2026lewm}. Inference time includes image encoding and planning, and excludes environment stepping and rendering. We
report the median of the within-episode median decision times.
All tasks used an NVIDIA RTX 4090. The reported times describe the stated implementations on
the hardware.

\subsection{Results and discussion}
\label{sec:results-discussion}

\begin{table*}[ht]
\centering
\small
\setlength{\tabcolsep}{4.5pt}
\caption{Success and rate and median solve time on 150 matched starts per task
on an NVIDIA RTX 4090. Solve time is measured in milliseconds per replan and excludes
simulation.}
\label{tab:fast-lewm-comparison}
\begin{tabular}{@{}lccc rrr@{}}
\toprule
& \multicolumn{3}{c}{Success rate}
& \multicolumn{3}{c}{Median solve time (ms)} \\
\cmidrule(lr){2-4} \cmidrule(lr){5-7}
Task & Fast-LeWM & LeWM & Ours & Fast-LeWM & LeWM & Ours \\
\midrule
Push-T (64D)
  & 131/150 (87.3\%) & 107/150 (71.3\%) & \textbf{139/150 (92.7\%)}
  & 133.7 & 332.0 & \textbf{20.6} \\
Two-Room (32D)
  & 139/150 (92.7\%) & 133/150 (88.7\%) & \textbf{150/150 (100.0\%)}
  & 134.1 & 330.6 & \textbf{6.8} \\
Reacher (32D)
  & 133/150 (88.7\%) & 125/150 (83.3\%) & \textbf{149/150 (99.3\%)}
  & 132.6 & 332.8 & \textbf{9.5} \\
OGBench Cube (64D)
  & 107/150 (71.3\%) & 106/150 (70.7\%) & \textbf{138/150 (92.0\%)}
  & 134.6 & 332.3 & \textbf{20.4} \\
\bottomrule
\end{tabular}
\end{table*}

\begin{table}[htbp]
\centering
\small
\caption{Comparison of CEM and SQP on 150 matched starts per task on
an NVIDIA RTX 4090. Each cell reports the success count and rate, and  the median latency per replan and per episode.}
\label{tab:cem-sqp-comparison}
\begin{tabular}{@{}lcc@{}}
\toprule
Task & CEM & SQP \\
\midrule
Two-Room
 & \shortstack{150/150 (100.0\%)\\9.9 / 50.2}
 & \shortstack{150/150 (100.0\%)\\\textbf{6.8 / 40.2}} \\
\addlinespace
Reacher
 & \shortstack{148/150 (98.7\%)\\14.5 / 102.5}
 & \shortstack{\textbf{149/150 (99.3\%)}\\\textbf{9.5 / 90.3}} \\
\addlinespace
Push-T
 & \shortstack{\textbf{139/150 (92.7\%)}\\\textbf{9.6 / 113.6}}
 & \shortstack{135/150 (90.0\%)\\20.6 / 167.1} \\
\addlinespace
OGBench Cube
 & \shortstack{136/150 (90.7\%)\\21.0 / 127.1}
 & \shortstack{\textbf{138/150 (92.0\%)}\\\textbf{20.4 / 124.1}} \\
\bottomrule
\end{tabular}
\end{table}

\paragraph{Model accuracy.}
\begin{table}[tbp]
\centering
\small
\caption{Mean latent MSE after one and 25 actions,
averaged over 150 benchmark starts per task.}
\label{tab:latent-model-error}
\begin{tabular}{@{}lrr@{}}
\toprule
Task & 1 action & 25 actions \\
\midrule
Two-Room    & 0.00444 & 0.03857 \\
Reacher     & 0.00083 & 0.02023 \\
Push-T      & 0.00411 & 0.04214 \\
OGBench Cube & 0.00076 & 0.03314 \\
\bottomrule
\end{tabular}
\end{table}

Table~\ref{tab:latent-model-error} reports the mean squared error of the latent dynamics in the fours tasks. The error is averaged over 150 benchmark starts per task. 

\begin{figure}[H]
\centering
\includegraphics[width=\linewidth]{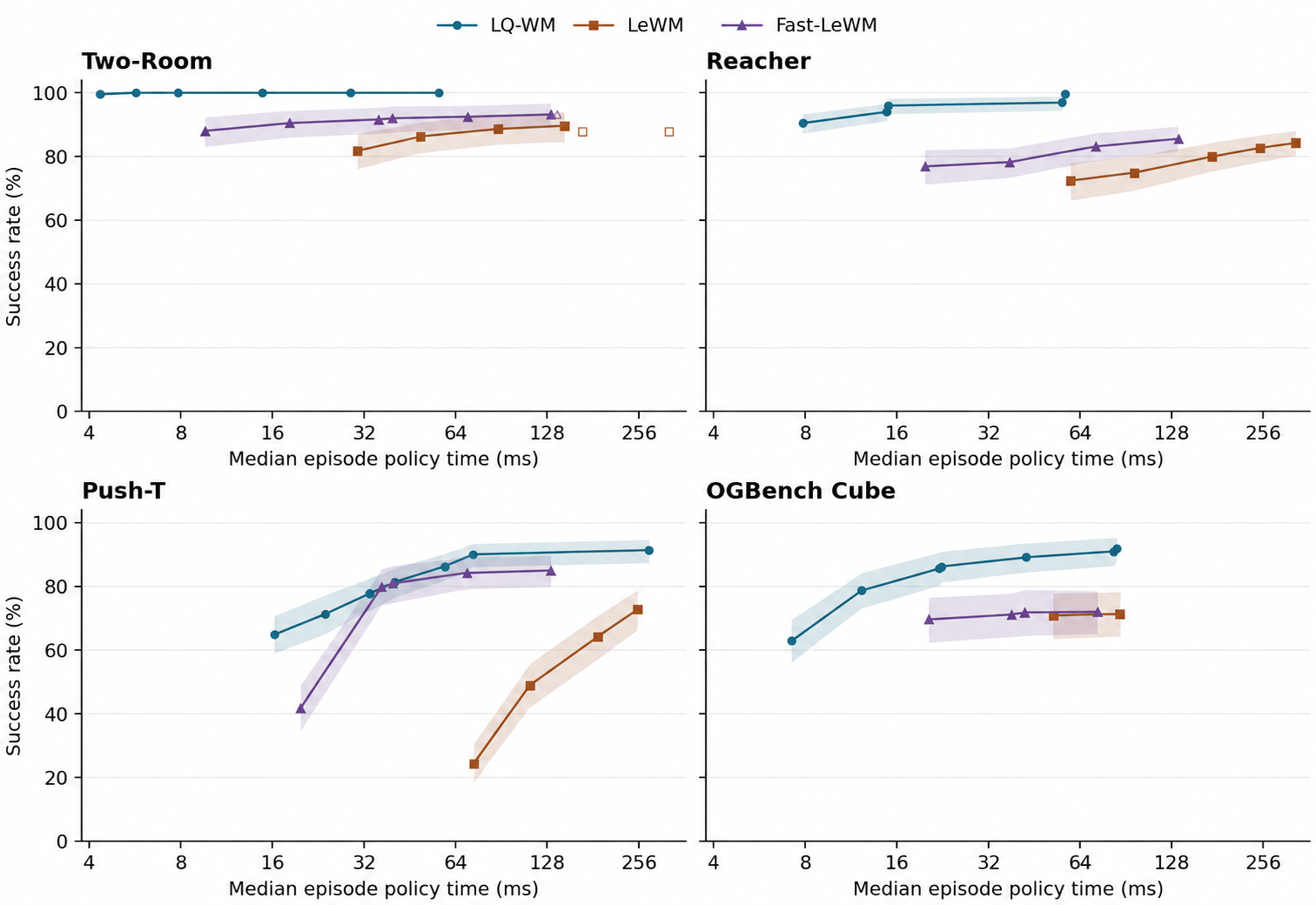}
\caption{Success--latency over the tested CEM parameters on 150 matched starts per task, with three planner
seeds per start. Shaded bands connect pointwise 95\% 
confidence intervals obtained by resampling starts.}
\label{fig:success-latency-frontiers}
\end{figure}

\paragraph{Control performance.}
Table~\ref{tab:fast-lewm-comparison} reports the comparison of our model with LeWM and
Fast-LeWM. Across the four tasks, LQ-WM achieves $90.7\%$--$100.0\%$
success rate and a median per-replan latency of $9.9$--$22.1$\,ms. It has the
highest measured success and shortest median solve time on each task.
Table~\ref{tab:cem-sqp-comparison} reports success rate  and latency for the CEM
and SQP controller configurations.
Figure~\ref{fig:success-latency-frontiers} reports the best measured
success rates across CEM budgets and replanning cadences.

\begin{table}[h]
\centering
\small
\caption{Success on 150 matched starts per task. Push-T already uses
a zero slew weight.}
\label{tab:decoder-slew-ablations}
\begin{tabular}{@{}lccc@{}}
\toprule
Task & current model & \shortstack{Retrained\\without decoder}
     & \shortstack{Zero slew\\penalty} \\
\midrule
Two-Room     & 150/150 (100\%)  & 150/150 (100\%)  & 150/150 (100\%) \\
Reacher      & 149/150 (99.3\%) & 148/150 (98.7\%) & 149/150 (99.3\%) \\
Push-T       & 139/150 (92.7\%) & 134/150 (89.3\%) & \textemdash \\
OGBench Cube & 138/150 (92.0\%) & 136/150 (90.7\%) & 136/150 (90.7\%) \\
\bottomrule
\end{tabular}
\end{table}

\paragraph{More ablations}


Table~\ref{tab:decoder-slew-ablations} compares the two ablations on
150 matched starts per task. Retraining without the decoder  left Two-Room at 150 successes and reduced success by one
start on Reacher, five on Push-T, and two on OGBench Cube. With the
baseline models fixed, setting the slew weight to zero preserved the
success counts on Two-Room and Reacher and reduced Cube success by two
starts. Push-T already uses a zero slew weight.

\section{Theoretical Analysis}
\label{sec:theory}
In this section we proves Theorem~\ref{thm:uni-appro}, which shows that a finite-dimensional model with bilinear lifted dynamics and quadratic costs can approximate the trajectories and objective values of the finite-horizon nonlinear control problem below to arbitrary accuracy.

Let the observation set $\mathcal O \subset \mathbb{R}^d$ and the action set $\mathcal U \subset \mathbb{R}^{d_u}$ be compact, and let $\mathcal O_g$ be a compact metric space of goal observations. 
Suppose that  the underlying dynamics satisfy
\begin{equation}
\label{eq: real_dynamic}
    \vo_{t+1}=F(\vo_t,\vu_t), \qquad t=0,\ldots,H-1,
\end{equation}
where $F:\mathcal O\times\mathcal U\to\mathcal O$ is the continuous transition function.

Fix an integer planning horizon $H>1$. Let $q_t: \mathcal O \times \mathcal O_g \to [0,\infty)$ be continuous for $t=0,\ldots,H$. For a goal observation $\vo_g\in\mathcal O_g$, the running cost at time $t<H$ is $q_t(\vo_t,\vo_g)$ and the terminal cost is $q_H(\vo_H,\vo_g)$. The state encoder $E_s$ and decoder $\mD_s$ below play the roles of the learned maps $E_\vtheta$ and $D_\vxi$ in Section~\ref{sec:latent-dynamics}. Let $\mR_k \succeq 0$ and define
\[
J(\vU;\vo_0,\vo_g)
 = \sum_{t=0}^{H-1}\bigl[q_t(\vo_t,\vo_g)+\vu_t^\top\mR_t\vu_t\bigr]+q_H(\vo_H,\vo_g),
 \qquad \vU=\vu_{0:H-1}\in\mathcal U^H.
\]

\begin{remark}[State augmentation in Section~\ref{sec:latent-dynamics}]
    Take the latent history $\vz_{t-T+1:t}$ and the past actions $\vu_{t-T+1:t-1}$ as the augmented state.
    Given the current action $\vu_t$, equation~\eqref{eq:rgb-action-affine-transition} determines $\vz_{t+1}$.
    Shifting both histories forward by one step gives an update of the form~\eqref{eq: real_dynamic}.
\end{remark}

\begin{theorem}[Universal Approximation] \label{thm:uni-appro}
For every $\epsilon_s,\epsilon_J>0$, there exist finite integers $d_l,M$, continuous state and action encoders $E_s:\mathcal O\to\mathbb R^{d_l}$, $E_a:\mathcal U\to\mathbb R^{d_a}$ with $d_a=d_u+M$, a linear state decoder $\mD_s\in\mathbb R^{d\times d_l}$, a linear action decoder $\mD_a\in\mathbb R^{d_u\times d_a}$, constant matrices $\mK_1,\ldots,\mK_M\in\mathbb R^{d_l\times d_l}$, and continuous positive definite matrices $\mQ_k:\mathcal O_g\to\mathbb R^{d_l\times d_l}$, such that the following statements hold.
\begin{enumerate}
    \item (Consistency of state and action encodings)
    Both state and action encoders are injective and 
\begin{equation}
        \mD_s E_s(\vo)=\vo, \qquad \mD_a E_a(\vu)=\vu.
    \end{equation}
     
    \item Define the bilinear lifted dynamics by
    \begin{equation}\label{eqn:dynamics}
        \vz_0=E_s(\vo_0), \qquad
        \vz_{k+1}=\sum_{j=1}^M a_{k,d_u+j}\mK_j\vz_k,
        \qquad \va_k=E_a(\vu_k),
    \end{equation}
    and the corresponding quadratic objective by
    \begin{equation}
        \widehat J(\va_{0:H-1};\vo_0,\vo_g)
        =\sum_{t=0}^{H-1}\bigl[\vz_t^\top\mQ_t(\vo_g)\vz_t
          +\va_t^\top\bar{\mR}_t\va_t\bigr]
          +\vz_H^\top\mQ_H(\vo_g)\vz_H,
    \end{equation}
    where $\bar{\mR}_k=\mD_a^\top\mR_k \mD_a\succeq0$.
    The following bounds hold uniformly over all initial observations $\vo_0\in\mathcal O$, goal observations $\vo_g\in\mathcal O_g$, and physical action sequences $\vU\in\mathcal U^H$.
    \begin{equation}\label{eqn:state-appro}
        \sup_{\vo_0,\vU}\max_{0\le k\le H}\|\mD_s\vz_k-\vo_k\|_\infty<\epsilon_s,
    \end{equation}
    \begin{equation}\label{eqn:obj-appro}
        \sup_{\vo_0,\vo_g,\vU}
        |\widehat J(E_a(\vU);\vo_0,\vo_g)-J(\vU;\vo_0,\vo_g)|<\epsilon_J.
    \end{equation}
\end{enumerate}
\end{theorem}

Let $\mathcal A:=E_a(\mathcal U)$ be the set of admissible embedded actions.
For an action sequence $\vU=\vu_{0:H-1}$, write
$\vA:=E_a(\vU)=\va_{0:H-1}$, where encoder $E_a$ and decoder $\mD_a$
act componentwise on action sequences.

\begin{proof}
We construct the encoders, decoders, and bilinear lifted dynamics of Theorem~\ref{thm:uni-appro}.

\paragraph{First step.}
We first approximate the running and terminal costs by quadratic forms in the lifted latent system. In fact, it suffices  to  approximate $
\sqrt{q_k}$ by a linear combination of state features. To this end, consider the real algebra
\begin{equation}
    S = \Bigl\{\sum_{\ell=1}^L v_\ell(\vo)b_\ell(\vo_g): L < \infty,\ v_\ell \in C(\mathcal O),\ b_\ell \in C(\mathcal O_g)\Bigr\}.
\end{equation}

It is straightforward to check that $S$ is an algebra that contains constants and separates points. By the real Stone--Weierstrass theorem \citep[Theorem~7.32]{rudin1976principles}, $S$ is uniformly dense in $C(\mathcal O\times\mathcal O_g)$.

Since $q_k$ is continuous for all $k$, $\sqrt{q_k} \in C(\mathcal O\times\mathcal O_g)$ and we can approximate every $\sqrt{q_k}$ by an element in $S$. Without loss of generality, assume that we have a common family of features $v_\ell(\vo), \ell=1,\ldots,L$ and continuous functions $b_{k\ell}:\mathcal O_g \to \mathbb{R}$ such that \begin{equation}
    \sup_{\vo,\vo_g} \Bigl|\sqrt{q_k(\vo,\vo_g)}-\sum_{\ell=1}^L v_\ell(\vo)b_{k\ell}(\vo_g)\Bigr|<\delta, \quad k=0,\ldots,H
\end{equation}
where $\delta>0$ is a constant to be fixed later. Since we can always expand the family of features, we may also assume that $v_i(\vo)=o_i,\ i=1,\ldots,d$ and $1 \in \{v_1,\ldots,v_L\}$.

By continuity of $b_{k\ell}$ and the compactness of $\mathcal O_g$, there is a common upper bound \begin{equation}
    B=\max_{0\le k\le H}\max_{\vo_g\in\mathcal O_g}\sum_{\ell=1}^L |b_{k\ell}(\vo_g)|<\infty.
\end{equation}

\paragraph{Second step.} We next lift the actions by constructing an appropriate encoder.  To achieve this, fix a radius $r>0$. By compactness of the action space, there exists an $r/2$-net $\vu^{(1)},\ldots,\vu^{(M)}\in\mathcal U$: that is, for every $\vu\in\mathcal U$, there exists some $\vu^{(j)}$ such that $\|\vu-\vu^{(j)}\|_\infty\le r/2$. We call $\vu^{(1)},\ldots,\vu^{(M)}$ on-the-grid actions, and define  \begin{equation}
    \beta_j(\vu)=\max\{0,r-\|\vu-\vu^{(j)}\|_\infty\}, \quad
    \lambda_j(\vu)=\frac{\beta_j(\vu)}{\sum_{i=1}^M\beta_i(\vu)}.
\end{equation}

The denominator is at least $r/2$ so $\lambda_j$ is well-defined. Moreover we have \begin{equation}
    \lambda_j(\vu)\geq 0,\qquad \sum_j\lambda_j(\vu)=1,\qquad
    \lambda_j(\vu)>0 \ \Rightarrow\ \|\vu-\vu^{(j)}\|_\infty<r.
\end{equation}
Now we can define our action encoder $E_a$ by \begin{equation}
    E_a(\vu) = (\vu,\lambda_1(\vu),\ldots,\lambda_M(\vu)).
\end{equation}

The corresponding  decoder is obviously $\mD_a=\begin{bmatrix}\mI_{d_u}&\mzero_{d_u\times M}\end{bmatrix}\in\mathbb R^{d_u\times d_a}$, which is linear and satisfies $\mD_a E_a(\vu)=\vu$. Moreover, the image $\mathcal A=E_a(\mathcal U)$ is compact and $E_a(\mD_a\va)=\va,\ \forall\va\in\mathcal A$, and we establish a one-to-one mapping between $\mathcal U$ and $\mathcal A$. The action cost terms are also recovered exactly as \begin{equation}
    \va_k^\top\bar{\mR}_k\va_k=(\mD_a\va_k)^\top\mR_k(\mD_a\va_k)
        =\vu_k^\top\mR_k\vu_k
        \quad\text{when }\va_k=E_a(\vu_k),\quad \bar{\mR}_k=\mD_a^\top\mR_k \mD_a.
\end{equation}

\paragraph{Third step.} We use the pullback operation from Koopman theory \citep[Eq.~(7)]{korda2018koopmanmpc} to construct the state encoder. For each fixed action $\vu$, let $F_{\vu}(\vo):=F(\vo,\vu)$. The associated Koopman operator acts on observables by \begin{equation}
    \mathcal K_{\vu}:C(\mathcal O)\to C(\mathcal O),\qquad
    (\mathcal K_{\vu}v)(\vo)=v(F_{\vu}(\vo)).
\end{equation}
 Now, fix the  on-the-grid actions and denote $F_j:=F_{\vu^{(j)}}$ for brevity. For a word $w = (j_1,\ldots,j_s)$ which lists actions in time order, we define the composition \begin{equation}
    F_w = F_{j_s}\circ F_{j_{s-1}}\circ\cdots\circ F_{j_1},\quad F_{\varnothing}=\mathrm{id}.
\end{equation}

We write $v_{\ell,w}(\vo)=v_\ell(F_w(\vo))$. Our state encoder will contain all coordinates $v_{\ell,w}(\vo)$ for $1\leq\ell\leq L$ and $0\leq |w|\leq H$, where $|w|$ denotes the length of the word $w$. Namely, \begin{equation}
    E_s(\vo)=(v_{\ell,w}(\vo))_{1\leq\ell\leq L,\;0\leq |w|\leq H},\quad d_l=L\sum_{i=0}^H M^i.
\end{equation}
Notice that every coordinate is a continuous function of $\vo$. The corresponding linear decoder is $\mD_s=\begin{bmatrix}\mI_d&\mzero_{d\times(d_l-d)}\end{bmatrix}\in\mathbb R^{d\times d_l}$ because the first $d$ coordinates $v_{1,\varnothing},\ldots,v_{d,\varnothing}$, when evaluated on $\vo$, simply give $o_1,\ldots,o_d$. That is, we have constructed another one-to-one mapping for states.

\paragraph{Fourth step.} We construct an update that is linear in the lifted state for each fixed action. For each grid action, the pullback identity is \begin{equation}
    \mathcal K_{\vu^{(j)}}v_{\ell,w}=v_{\ell,(j,w)}
\end{equation}
where $(j,w)$ means adding the prefix $j$ to the word $w$. Indeed, $$(\mathcal K_{\vu^{(j)}}v_{\ell,w})(\vo)=v_\ell(F_w(F_j(\vo)))=v_{\ell,(j,w)}(\vo).$$

An important observation is that these pullbacks can be implemented via linear transformations. To see this,  define constant matrices $\mK_j$ by specifying their rows: \begin{equation}
    (\mK_j\vz)_{\ell,w}=\begin{cases}
        z_{\ell,(j,w)}, & |w|<H,\\
        0, & |w|=H.
    \end{cases}
\end{equation}
In $\mK_j$, every row corresponding to a non-terminal word $w$ will have exactly one entry equal to 1, and all other entries are 0. In particular, at any encoded state we have \begin{equation}
    (\mK_j E_s(\vo))_{\ell,w}=v_{\ell,(j,w)}(\vo)=v_{\ell,w}(F_j(\vo))\quad\text{if }|w|<H,
\end{equation}
and  the identity $(\mK_{j_0} E_s(\vo_0))_{\ell,\varnothing}=(E_s(\vo_0))_{\ell,(j_0)}=v_\ell(F_{j_0}(\vo_0))$. More generally, it is easy to see by induction that $(\mK_{j_{k-1}}\cdots\mK_{j_0}E_s(\vo_0))_{\ell,w}=(E_s(\vo_0))_{\ell,(j_0,\ldots,j_{k-1},w)}$ whenever $|w|+k\le H$.

For an arbitrary action $\vu$, we define \begin{equation}
    \mK(\vu):=\sum_{j=1}^M\lambda_j(\vu)\mK_j,
\end{equation}
and let
$\vz_{k+1}=\mK(\vu_k)\vz_k$. Substituting $\va_k=E_a(\vu_k)$ into~\eqref{eqn:dynamics} gives this update, which is bilinear in $\vz_k$ and the encoded action $\va_k$.

We now bound the errors in the decoded trajectory and the quadratic objective.

\paragraph{Final step.}
Note that \begin{equation}\label{eqn:expand}
    (\vz_k)_{\ell,\varnothing}
      =\sum_{j_0,\ldots,j_{k-1}}\Bigl(\prod_{s=0}^{k-1}\lambda_{j_s}(\vu_s)\Bigr)
        v_\ell\bigl(F_{(j_0,\ldots,j_{k-1})}(\vo_0)\bigr),
\end{equation}
where all weights are nonnegative and sum up to 1: $$\sum_{j_0,\ldots,j_{k-1}}\prod_{s=0}^{k-1}\lambda_{j_s}(\vu_s)=\prod_{s=0}^{k-1}\Bigl(\sum_{j_s}\lambda_{j_s}(\vu_s)\Bigr)=1.$$
 The equation above shows that our prediction is actually a convex combination of observable values collected from trajectories with on-the-grid actions. So we will use $(\vz_k)_{\ell,\varnothing},\ \ell=1,\ldots,d$  to predict the actual state $\vo_k$.

First, fix an initial state $\vo_0$ and an action sequence $\vU=\vu_{0:H-1}$. For each grid word $w=(j_0,\ldots,j_{k-1})$ with positive weight in~\eqref{eqn:expand}, define its trajectory by
\[
    \vo'_0=\vo_0,\qquad \vo'_{s+1}=F(\vo'_s,\vu^{(j_s)}),\qquad 0\le s<k.
\]
Its endpoint is $\vo'_k=F_w(\vo_0)$. The nonzero weights imply that $\|\vu^{(j_s)}-\vu_s\|_\infty<r$. For each $1\le k\le H$, the rollout map $(\vo_0,\vu_{0:k-1})\mapsto\vo_k$ is continuous on the compact set $\mathcal O\times\mathcal U^k$, hence uniformly continuous. Since there are only finitely many $k$, a single sufficiently small grid radius $r$ ensures that $\|\vo'_k-\vo_k\|_\infty\le\epsilon_s/2$ for every such trajectory. Therefore, for the convex combination we also have \begin{equation}
    \|\mD_s\vz_k-\vo_k\|_\infty\le\epsilon_s/2.
\end{equation}
These bounds hold simultaneously for every start state and action sequence, thus proving Equation~(\ref{eqn:state-appro}).

We can also control the error between $(\vz_k)_{\ell,\varnothing}$ and $v_\ell(\vo_k)$ for every feature $\ell=1,\ldots,L$. The maps $(\vo_0,\vu_{0:k-1})\mapsto v_\ell(\vo_k)$ are uniformly continuous on the same compact domains. Since $k$ and $\ell$ range over finite sets, we can take $r$ small enough that $|v_\ell(\vo'_k)-v_\ell(\vo_k)|\le\delta/(1+B)$ for every such grid trajectory and every feature. Thus \begin{equation}
    |(\vz_k)_{\ell,\varnothing}-v_\ell(\vo_k)|
    \le\sum_{j_0,\ldots,j_{k-1}}\Bigl(\prod_{s=0}^{k-1}\lambda_{j_s}(\vu_s)\Bigr)
        |v_{\ell,(j_0,\ldots,j_{k-1})}(\vo_0)-v_\ell(\vo_k)|
    \le\frac{\delta}{1+B}.
\end{equation}

Next, we control the error of the objective function. Let $\tilde{\vb}_k(\vo_g)\in\mathbb R^{d_l}$ have values $b_{k\ell}(\vo_g)$ in the coordinates with $w=\varnothing$, and have value 0 elsewhere. Set $\mQ_k(\vo_g)=\tilde{\vb}_k(\vo_g)\tilde{\vb}_k(\vo_g)^\top$. This matrix is symmetric positive semidefinite and depends continuously on $\vo_g$. By construction, \begin{equation}
    \vz_k^\top\mQ_k(\vo_g)\vz_k=\hat s_k^2,\quad
    \hat s_k=\sum_{\ell=1}^L b_{k\ell}(\vo_g)(\vz_k)_{\ell,\varnothing}.
\end{equation}
With $s_k=\sqrt{q_k(\vo_k,\vo_g)}$, we obtain \begin{equation}
    \begin{aligned}
    |\hat s_k-s_k|
    &\le \Bigl|\sum_\ell b_{k\ell}(\vo_g)\bigl((\vz_k)_{\ell,\varnothing}-v_\ell(\vo_k)\bigr)\Bigr|
         +\Bigl|\sum_\ell b_{k\ell}(\vo_g)v_\ell(\vo_k)-s_k\Bigr|\\
    &\le B\,\frac{\delta}{1+B}+\delta\le 2\delta.
    \end{aligned}
\end{equation}
Let $M_q=\max_{0\le k\le H}\max_{\vo\in\mathcal O,\vo_g\in\mathcal O_g}q_k(\vo,\vo_g)<\infty$. Then $|s_k|\le\sqrt{M_q}$ and $|\hat s_k|\le\sqrt{M_q}+2\delta$. Therefore, \begin{equation}
    |\vz_k^\top\mQ_k(\vo_g)\vz_k-q_k(\vo_k,\vo_g)|
     =|\hat s_k^2-s_k^2|\le 2\delta(2\sqrt{M_q}+2\delta).
\end{equation}
The lift preserves the action penalty. The absolute difference between the two total costs, $|\widehat J-J|$, is therefore at most $(H+1)\,2\delta(2\sqrt{M_q}+2\delta)$. Choose $\delta$ sufficiently small and then $r$ sufficiently small to obtain both~\eqref{eqn:state-appro} and~\eqref{eqn:obj-appro}.

Finally, to obtain positive definite weights, apply the preceding construction with objective tolerance $\epsilon_J/2$. For $\rho>0$, replace the weights by
\[
    \mQ_k(\vo_g)=\tilde{\vb}_k(\vo_g)\tilde{\vb}_k(\vo_g)^\top+\rho\mI_{d_l},
    \qquad k=0,\ldots,H.
\]
These weights depend continuously on $\vo_g$ and satisfy $\mQ_k(\vo_g)\succeq\rho\mI_{d_l}\succ0$. The added cost is $\rho\sum_{k=0}^H\|\vz_k\|_2^2$, which   has a finite maximum
with a fixed  lift, because each $\vz_k$ depends continuously on $(\vo_0,\vU)$ in the compact set $\mathcal O\times\mathcal U^H$. We can choose $\rho$ small enough so that the added cost is uniformly less than $\epsilon_J/2$, and the triangle inequality gives~\eqref{eqn:obj-appro}.

\end{proof}

\begin{corollary} Following the notations of Theorem~\ref{thm:uni-appro}, define \begin{equation}
    \begin{aligned}
    V^*(\vo_0,\vo_g)&=\min_{\vU\in\mathcal U^H} J(\vU;\vo_0,\vo_g),\\
    \widehat V^*(\vo_0,\vo_g)&=\min_{\vA\in\mathcal A^H}
        \widehat J(\vA;\vo_0,\vo_g).
    \end{aligned}
\end{equation}
Then these minima exist and satisfy \begin{equation}
    \sup_{\vo_0,\vo_g}|\widehat V^*(\vo_0,\vo_g)-V^*(\vo_0,\vo_g)|<\epsilon_J.
\end{equation}
And for any $\epsilon$-optimal control sequence $\vA\in\mathcal A^H$ such that \begin{equation}
    \widehat J(\vA;\vo_0,\vo_g)\le\widehat V^*(\vo_0,\vo_g)+\epsilon,
\end{equation}
the decoded action sequence satisfies \begin{equation}
    J(\mD_a(\vA);\vo_0,\vo_g)-V^*(\vo_0,\vo_g)\le 2\epsilon_J+\epsilon.
\end{equation}
\end{corollary}

\newpage

\bibliographystyle{plainnat}
\bibliography{ref}

@article{maes2026lewm,
  title   = {{LeWorldModel}: Stable End-to-End Joint-Embedding
             Predictive Architecture from Pixels},
  author  = {Maes, Lucas and {Le Lidec}, Quentin and Scieur, Damien
             and LeCun, Yann and Balestriero, Randall},
  journal = {arXiv preprint arXiv:2603.19312},
  year    = {2026},
  note    = {Version 3},
  doi     = {10.48550/arXiv.2603.19312},
  url     = {https://arxiv.org/abs/2603.19312v3}
}

@inproceedings{zhou2025dinowm,
  title     = {{DINO-WM}: World Models on Pre-trained Visual Features
               Enable Zero-shot Planning},
  author    = {Zhou, Gaoyue and Pan, Hengkai and LeCun, Yann and Pinto, Lerrel},
  booktitle = {Proceedings of the 42nd International Conference on Machine Learning},
  volume    = {267},
  pages     = {79115--79135},
  publisher = {PMLR},
  year      = {2025},
  url       = {https://proceedings.mlr.press/v267/zhou25t.html}
}

@inproceedings{sobal2025pldm,
  title     = {Learning from Reward-Free Offline Data:
               A Case for Planning with Latent Dynamics Models},
  author    = {Sobal, Uladzislau and Zhang, Wancong and Cho, Kyunghyun
               and Balestriero, Randall and Rudner, Tim G. J. and LeCun, Yann},
  booktitle = {Advances in Neural Information Processing Systems},
  volume    = {38},
  year      = {2025},
  doi       = {10.52202/085713-1465},
  url       = {https://proceedings.neurips.cc/paper_files/paper/2025/hash/3e7cf447f21cd11c846463affefce665-Abstract-Conference.html}
}

@article{gao2026fastlewm,
  title   = {Fast {LeWorldModel}},
  author  = {Gao, Yuntian and Xu, Xiangyu},
  journal = {arXiv preprint arXiv:2606.26217},
  year    = {2026},
  note    = {Version 2},
  url     = {https://arxiv.org/abs/2606.26217v2}
}

@article{kuang2026lpwm,
  title   = {{LpWM}: A Case for Sparse Representations in World Models},
  author  = {Kuang, Yilun and Dagade, Yash and {Le Lidec}, Quentin
             and Maes, Lucas and Balestriero, Randall and LeCun, Yann},
  journal = {arXiv preprint arXiv:2608.22764},
  year    = {2026},
  note    = {Version 1},
  url     = {https://arxiv.org/abs/2608.22764v1}
}

@article{zhang2026deltajepa,
  title   = {{Delta-JEPA}: Learning Action-Sensitive World Models
             via Latent Difference Decoding},
  author  = {Zhang, Zhenghao and Wang, Yuanxiang and Guan, Zhenyu
             and Yang, Yujia and Shi, Bingkang and Zong, Tianyu
             and Yi, Hongzhu and Chao, Guoqing and Chen, Xingchen
             and Yang, Tiankun and Bao, Chenxi and Yu, Tao
             and Zhou, Jingjing and Xu, Jungang},
  journal = {arXiv preprint arXiv:2606.31232},
  year    = {2026},
  note    = {Version 1},
  doi     = {10.48550/arXiv.2606.31232},
  url     = {https://arxiv.org/abs/2606.31232v1}
}

@article{zhang2026hierarchical,
  title   = {Hierarchical Planning with Latent World Models},
  author  = {Zhang, Wancong and Terver, Basile and Zholus, Artem
             and Chitnis, Soham and Sutaria, Harsh and Assran, Mido
             and Balestriero, Randall and Bar, Amir and LeCun, Yann
             and Ballas, Nicolas},
  journal = {arXiv preprint arXiv:2604.03208},
  year    = {2026},
  note    = {Version 3; accepted at CoRL 2026},
  doi     = {10.48550/arXiv.2604.03208},
  url     = {https://arxiv.org/abs/2604.03208v3}
}

@article{zhang2026hjepa,
  title   = {{H-JEPA}: End-to-End Learning of Hierarchical World Models
             for Visual Planning},
  author  = {Zhang, Wancong and Terver, Basile and Rabbat, Michael
             and LeCun, Yann and Balestriero, Randall},
  journal = {arXiv preprint arXiv:2610.06805},
  year    = {2026},
  note    = {Version 2},
  doi     = {10.48550/arXiv.2610.06805},
  url     = {https://arxiv.org/abs/2610.06805v2}
}

@book{rudin1976principles,
  author    = {Rudin, Walter},
  title     = {Principles of Mathematical Analysis},
  edition   = {Third},
  publisher = {McGraw-Hill},
  address   = {New York},
  year      = {1976}
}

@article{korda2018koopmanmpc,
  title   = {Linear Predictors for Nonlinear Dynamical Systems:
             {Koopman} Operator Meets Model Predictive Control},
  author  = {Korda, Milan and Mezi{\'{c}}, Igor},
  journal = {Automatica},
  volume  = {93},
  pages   = {149--160},
  year    = {2018},
  doi     = {10.1016/j.automatica.2018.03.046},
  url     = {https://arxiv.org/abs/1611.03537v3}
}

@inproceedings{li2020compositional,
  title     = {Learning Compositional {Koopman} Operators for Model-Based Control},
  author    = {Li, Yunzhu and He, Hao and Wu, Jiajun
               and Katabi, Dina and Torralba, Antonio},
  booktitle = {International Conference on Learning Representations},
  year      = {2020},
  url       = {https://arxiv.org/abs/1910.08264v2}
}

@inproceedings{mondal2024koopman,
  title     = {Efficient Dynamics Modeling in Interactive Environments
               with {Koopman} Theory},
  author    = {Mondal, Arnab Kumar and Panigrahi, Siba Smarak
               and Rajeswar, Sai and Siddiqi, Kaleem and Ravanbakhsh, Siamak},
  booktitle = {International Conference on Learning Representations},
  year      = {2024},
  url       = {https://arxiv.org/abs/2306.11941v4}
}

@article{cibulka2025dictionaryfree,
  title   = {Dictionary-Free {Koopman} Model Predictive Control
             with Nonlinear Input Transformation},
  author  = {Cibulka, V{\'{i}}t and Korda, Milan and Hani{\v{s}}, Tom{\'{a}}{\v{s}}},
  journal = {SIAM Journal on Applied Dynamical Systems},
  volume  = {24},
  number  = {1},
  pages   = {94--130},
  year    = {2025},
  doi     = {10.1137/23M1597174},
  url     = {https://doi.org/10.1137/23M1597174}
}

@inproceedings{zhang2026lalqr,
  title     = {Latent Linear Quadratic Regulator for Robotic Control Tasks},
  author    = {Zhang, Yuan and Yang, Shaohui and Ohtsuka, Toshiyuki
               and Jones, Colin and Boedecker, Joschka},
  booktitle = {Proceedings of The 8th Annual Learning for Dynamics and Control Conference},
  volume    = {331},
  pages     = {1620--1637},
  publisher = {PMLR},
  year      = {2026},
  url       = {https://proceedings.mlr.press/v331/zhang26b.html}
}

@inproceedings{chi2023diffusion,
  title     = {Diffusion Policy: Visuomotor Policy Learning
               via Action Diffusion},
  author    = {Chi, Cheng and Feng, Siyuan and Du, Yilun
               and Xu, Zhenjia and Cousineau, Eric
               and Burchfiel, Benjamin CM and Song, Shuran},
  booktitle = {Proceedings of Robotics: Science and Systems},
  year      = {2023},
  address   = {Daegu, Republic of Korea},
  month     = jul,
  doi       = {10.15607/RSS.2023.XIX.026},
  url       = {https://roboticsproceedings.org/rss19/p026.html}
}

@inproceedings{park2025ogbench,
  title     = {{OGBench}: Benchmarking Offline Goal-Conditioned {RL}},
  author    = {Park, Seohong and Frans, Kevin
               and Eysenbach, Benjamin and Levine, Sergey},
  booktitle = {International Conference on Learning Representations},
  year      = {2025},
  url       = {https://arxiv.org/abs/2410.20092}
}

@article{ha2018worldmodels,
  title   = {World Models},
  author  = {Ha, David and Schmidhuber, J{\"u}rgen},
  journal = {arXiv preprint arXiv:1803.10122},
  year    = {2018},
  doi     = {10.48550/arXiv.1803.10122},
  url     = {https://arxiv.org/abs/1803.10122}
}

@article{hafner2025dreamer,
  title   = {Mastering Diverse Control Tasks through World Models},
  author  = {Hafner, Danijar and Pasukonis, Jurgis and Ba, Jimmy
             and Lillicrap, Timothy},
  journal = {Nature},
  volume  = {640},
  pages   = {647--653},
  year    = {2025},
  doi     = {10.1038/s41586-025-08744-2},
  url     = {https://www.nature.com/articles/s41586-025-08744-2}
}

@misc{lecun2022path,
  title        = {A Path Towards Autonomous Machine Intelligence},
  author       = {LeCun, Yann},
  year         = {2022},
  howpublished = {OpenReview},
  note         = {Version 0.9.2},
  url          = {https://openreview.net/forum?id=BZ5a1r-kVsf}
}

@inproceedings{assran2023ijepa,
  title     = {Self-Supervised Learning from Images with a
               Joint-Embedding Predictive Architecture},
  author    = {Assran, Mahmoud and Duval, Quentin and Misra, Ishan
               and Bojanowski, Piotr and Vincent, Pascal and Rabbat, Michael
               and LeCun, Yann and Ballas, Nicolas},
  booktitle = {Proceedings of the IEEE/CVF Conference on Computer Vision
               and Pattern Recognition},
  pages     = {15619--15629},
  year      = {2023},
  url       = {https://arxiv.org/abs/2301.08243}
}

@article{ye2026dreamzero,
  title   = {World Action Models are Zero-shot Policies},
  author  = {Ye, Seonghyeon and Ge, Yunhao and Zheng, Kaiyuan
             and Gao, Shenyuan and Yu, Sihyun and Kurian, George
             and Indupuru, Suneel and Tan, You Liang and Zhu, Chuning
             and Xiang, Jiannan and Malik, Ayaan and Lee, Kyungmin
             and Liang, William and Ranawaka, Nadun and Gu, Jiasheng
             and Xu, Yinzhen and Wang, Guanzhi and Hu, Fengyuan
             and Narayan, Avnish and Bjorck, Johan and Wang, Jing
             and Kim, Gwanghyun and Niu, Dantong and Zheng, Ruijie
             and Xie, Yuqi and Wu, Jimmy and Wang, Qi and Julian, Ryan
             and Xu, Danfei and Du, Yilun and Chebotar, Yevgen
             and Reed, Scott and Kautz, Jan and Zhu, Yuke
             and Fan, Linxi and Jang, Joel},
  journal = {arXiv preprint arXiv:2602.15922},
  year    = {2026},
  note    = {Version 1},
  doi     = {10.48550/arXiv.2602.15922},
  url     = {https://arxiv.org/abs/2602.15922v1}
}

@inproceedings{hafner2019planet,
  title     = {Learning Latent Dynamics for Planning from Pixels},
  author    = {Hafner, Danijar and Lillicrap, Timothy and Fischer, Ian
               and Villegas, Ruben and Ha, David and Lee, Honglak
               and Davidson, James},
  booktitle = {Proceedings of the 36th International Conference on Machine Learning},
  volume    = {97},
  pages     = {2555--2565},
  publisher = {PMLR},
  year      = {2019},
  url       = {https://proceedings.mlr.press/v97/hafner19a.html}
}

@inproceedings{shen2025videovla,
  title     = {{VideoVLA}: Video Generators Can Be Generalizable
               Robot Manipulators},
  author    = {Shen, Yichao and Wei, Fangyun and Du, Zhiying
               and Liang, Yaobo and Lu, Yan and Yang, Jiaolong
               and Zheng, Nanning and Guo, Baining},
  booktitle = {Advances in Neural Information Processing Systems},
  volume    = {38},
  year      = {2025},
  url       = {https://openreview.net/forum?id=UPHlqbZFZB}
}

@article{assran2025vjepa2,
  title   = {{V-JEPA 2}: Self-Supervised Video Models Enable
             Understanding, Prediction and Planning},
  author  = {Assran, Mahmoud and Bardes, Adrien and Fan, David
             and Garrido, Quentin and Howes, Russell and Komeili, Mojtaba
             and Muckley, Matthew and Rizvi, Ammar and Roberts, Claire
             and Sinha, Koustuv and Zholus, Artem and Arnaud, Sergio
             and Gejji, Abha and Martin, Ada and Hogan, Francois Robert
             and Dugas, Daniel and Bojanowski, Piotr and Khalidov, Vasil
             and Labatut, Patrick and Massa, Francisco and Szafraniec, Marc
             and Krishnakumar, Kapil and Li, Yong and Ma, Xiaodong
             and Chandar, Sarath and Meier, Franziska and LeCun, Yann
             and Rabbat, Michael and Ballas, Nicolas},
  journal = {arXiv preprint arXiv:2506.09985},
  year    = {2025},
  note    = {Version 1},
  doi     = {10.48550/arXiv.2506.09985},
  url     = {https://arxiv.org/abs/2506.09985v1}
}

@misc{worldlabs2026atlas,
  title        = {{Atlas}: A World Model for Spatial Intelligence},
  author       = {{World Labs}},
  year         = {2026},
  month        = sep,
  howpublished = {Company research blog},
  note         = {Published September 1, 2026},
  url          = {https://www.worldlabs.ai/blog/atlas}
}

@misc{worldlabs2025marble,
  title        = {{Marble}: A Multimodal World Model},
  author       = {{World Labs}},
  year         = {2025},
  month        = nov,
  howpublished = {Company research blog},
  note         = {Published November 12, 2025},
  url          = {https://www.worldlabs.ai/blog/marble-world-model}
}

@misc{brooks2024sora,
  title        = {Video Generation Models as World Simulators},
  author       = {Brooks, Tim and Peebles, Bill and Holmes, Connor
                  and DePue, Will and Guo, Yufei and Jing, Li
                  and Schnurr, David and Taylor, Joe and Luhman, Troy
                  and Luhman, Eric and Ng, Clarence and Wang, Ricky
                  and Ramesh, Aditya},
  year         = {2024},
  month        = feb,
  howpublished = {{OpenAI} technical report},
  note         = {Published February 15, 2024},
  url          = {https://openai.com/index/video-generation-models-as-world-simulators/}
}

@inproceedings{pinneri2021icem,
  title     = {Sample-efficient Cross-Entropy Method for Real-time Planning},
  author    = {Pinneri, Cristina and Sawant, Shambhuraj and Blaes, Sebastian
               and Achterhold, Jan and Stueckler, Joerg and Rolinek, Michal
               and Martius, Georg},
  booktitle = {Proceedings of the 2020 Conference on Robot Learning},
  pages     = {1049--1065},
  year      = {2021},
  volume    = {155},
  series    = {Proceedings of Machine Learning Research},
  publisher = {PMLR},
  url       = {https://proceedings.mlr.press/v155/pinneri21a.html}
}

@inproceedings{watter2015embed,
  title={Embed to Control: A Locally Linear Latent Dynamics Model for Control from Raw Images},
  author={Watter, Manuel and Springenberg, Jost and Boedecker, Joschka and Riedmiller, Martin},
  booktitle={Advances in Neural Information Processing Systems},
  volume={28},
  pages={2746--2754},
  year={2015},
  publisher={Curran Associates, Inc.}
}

@article{bardes2024vjepa,
  title   = {Revisiting Feature Prediction for Learning Visual
             Representations from Video},
  author  = {Bardes, Adrien and Garrido, Quentin and Ponce, Jean
             and Chen, Xinlei and Rabbat, Michael and LeCun, Yann
             and Assran, Mahmoud and Ballas, Nicolas},
  journal = {arXiv preprint arXiv:2404.08471},
  year    = {2024},
  note    = {Version 1},
  url     = {https://arxiv.org/abs/2404.08471v1}
}

@article{balestriero2025lejepa,
  title   = {{LeJEPA}: Provable and Scalable Self-Supervised Learning
             Without the Heuristics},
  author  = {Balestriero, Randall and LeCun, Yann},
  journal = {arXiv preprint arXiv:2511.08544},
  year    = {2025},
  note    = {Version 3},
  url     = {https://arxiv.org/abs/2511.08544v3}
}

@article{schrittwieser2020muzero,
  title   = {Mastering Atari, Go, Chess and Shogi by Planning
             with a Learned Model},
  author  = {Schrittwieser, Julian and Antonoglou, Ioannis and Hubert, Thomas
             and Simonyan, Karen and Sifre, Laurent and Schmitt, Simon
             and Guez, Arthur and Lockhart, Edward and Hassabis, Demis
             and Graepel, Thore and Lillicrap, Timothy and Silver, David},
  journal = {Nature},
  volume  = {588},
  pages   = {604--609},
  year    = {2020},
  doi     = {10.1038/s41586-020-03051-4},
  url     = {https://www.nature.com/articles/s41586-020-03051-4}
}

@inproceedings{hansen2024tdmpc2,
  title     = {{TD-MPC2}: Scalable, Robust World Models for Continuous Control},
  author    = {Hansen, Nicklas and Su, Hao and Wang, Xiaolong},
  booktitle = {International Conference on Learning Representations},
  year      = {2024},
  url       = {https://arxiv.org/abs/2310.16828}
}

@inproceedings{bruce2024genie,
  title     = {Genie: Generative Interactive Environments},
  author    = {Bruce, Jake and Dennis, Michael D. and Edwards, Ashley
               and Parker-Holder, Jack and Shi, Yuge and Hughes, Edward
               and Lai, Matthew and Mavalankar, Aditi and Steigerwald, Richie
               and Apps, Chris and Aytar, Yusuf and Bechtle, Sarah Maria Elisabeth
               and Behbahani, Feryal and Chan, Stephanie C. Y. and Heess, Nicolas
               and Gonzalez, Lucy and Osindero, Simon and Ozair, Sherjil
               and Reed, Scott and Zhang, Jingwei and Zolna, Konrad
               and Clune, Jeff and {De Freitas}, Nando and Singh, Satinder
               and Rockt{\"a}schel, Tim},
  booktitle = {Proceedings of the 41st International Conference on Machine Learning},
  volume    = {235},
  pages     = {4603--4623},
  publisher = {PMLR},
  year      = {2024},
  url       = {https://proceedings.mlr.press/v235/bruce24a.html}
}

@article{pariente2026bilinear,
  title   = {Bilinear World Models: Learning Representations with
             Structured Dynamics for Efficient Control},
  author  = {Pariente, Antonio and Boero, Ignacio and Matni, Nikolai
             and Ribeiro, Alejandro},
  journal = {arXiv preprint arXiv:2609.36305},
  year    = {2026},
  note    = {Version 2},
  doi     = {10.48550/arXiv.2609.36305},
  url     = {https://arxiv.org/abs/2609.36305v2}
}

@article{koopman1931hamiltonian,
  title={Hamiltonian Systems and Transformation in Hilbert Space},
  author={Koopman, Bernard O.},
  journal={Proceedings of the National Academy of Sciences},
  volume={17},
  number={5},
  pages={315--318},
  year={1931},
  month={May},
  publisher={National Academy of Sciences},
  doi={10.1073/pnas.17.5.315},
  url={https://www.pnas.org/doi/10.1073/pnas.17.5.315}
}

\end{document}